\documentclass[pdflatex,sn-mathphys-num]{sn-jnl}
\usepackage[T1]{fontenc}
\usepackage{lmodern}
\usepackage{amsmath,amssymb,xcolor}
\usepackage{microtype}
\usepackage{etoolbox,needspace}
\makeatletter
\def\ps@manuscript{%
  \let\@oddhead\@empty\let\@evenhead\@empty
  \def\@oddfoot{\hfil\thepage\hfil}\let\@evenfoot\@oddfoot}
\makeatother
\hypersetup{
  hidelinks,
  pdftitle={A second-order result on Bank's conjecture for the gamma function},
  pdfauthor={Feng L\"u and Junfeng Xu},
  pdfkeywords={Bank's conjecture, gamma function, algebraic independence,
    differential transcendence, Nevanlinna theory}}
\newtheoremstyle{mainresult}
  {11pt plus 2pt minus 1pt}{11pt plus 2pt minus 1pt}
  {\small\itshape}{0pt}{\small\bfseries}{}{.5em}{}
\theoremstyle{mainresult}
\newtheorem{theorem}{Theorem}[section]
\newtheoremstyle{withproof}
  {11pt plus 2pt minus 1pt}{0pt}
  {\small\itshape}{0pt}{\small\bfseries}{}{.5em}{}
\theoremstyle{withproof}
\newtheorem{lemma}[theorem]{Lemma}
\newtheorem{corollary}[theorem]{Corollary}
\newtheorem{proposition}[theorem]{Proposition}
\newcommand{\C}{\mathbb C}
\newcommand{\ord}{\operatorname{ord}}
\newcommand{\wt}{\operatorname{wt}}
\newcommand{\doiurl}[1]{\mbox{\href{https://doi.org/#1}{\nolinkurl{https://doi.org/#1}}}}
\begin{document}
\title[A second-order result on Bank's conjecture]{A second-order result on Bank's conjecture\\for the gamma function}

\author[1]{\fnm{Feng} \sur{L\"u}}\email{lvfeng18@gmail.com}
\author*[2]{\fnm{Junfeng} \sur{Xu}}\email{xujunf@gmail.com}
\affil[1]{\orgdiv{College of Science}, \orgname{China University of Petroleum},
  \orgaddress{\city{Qingdao}, \state{Shandong} \postcode{266580}, \country{P.R. China}}}
\affil*[2]{\orgdiv{Department of Mathematics}, \orgname{Wuyi University},
  \orgaddress{\city{Jiangmen}, \state{Guangdong} \postcode{529020}, \country{P.R. China}}}

\abstract{Bank conjectured that every zero-free meromorphic function on the
complex plane with simple poles precisely at the nonpositive integers is
differentially transcendental over the field $K$ of meromorphic functions
$a$ whose Nevanlinna characteristic satisfies $T(r,a)=o(r)$. Each function in the
conjecture has the form $G=\Gamma\exp h$, where $h$ is entire.
We prove that $G$, $G'$ and $G''$ are algebraically independent over $K$
for every entire $h$. Thus we exclude all algebraic differential
equations of order at most two without restricting their total degree
or the growth of $h$. More generally, for $u=G'/G$ and any nonzero linear
differential operator $A$ over $K$, the functions $G$, $A(u)$ and
$(A(u))'$ are algebraically independent over $K$. Our proof uses the following estimate.
If a meromorphic function $f$ satisfies $N(r,f)=O(r)$ and $f,f'$
are algebraically dependent over $K$,
we construct a nonzero linear differential operator $B$ over $K$ such
that $m(r,B(f))=o(r)$. The construction combines finite-dimensional
linear algebra with a Clunie estimate. At higher orders we exclude relations of degree at
most three among any three distinct derivatives of $G$ and of degree at
most two among $G,G',G'',G'''$.}

\keywords{Bank's conjecture, gamma function, algebraic independence,
differential transcendence, Nevanlinna theory}
\pacs[Mathematics Subject Classification (2020)]{{34M15, 30D35, 33B15}}
\maketitle
\pagestyle{manuscript}
\thispagestyle{manuscript}

%\vspace{-18pt}
%{\small\noindent\textbf{Acknowledgements.}
%The authors thank the Guangdong Basic and Applied Basic Research
%Foundation for its support (Grant No.~2021A1515010062).\par}
\clearpage

% Keep displays clear of the surrounding text, also after a short line.
\newcommand{\setdisplayspace}[1]{%
  \setlength{\abovedisplayskip}{#1 plus 2pt minus 1pt}%
  \setlength{\belowdisplayskip}{\abovedisplayskip}%
  \setlength{\abovedisplayshortskip}{4pt plus 1pt minus 1pt}%
  \setlength{\belowdisplayshortskip}{\abovedisplayshortskip}}
\appto\normalsize{\setdisplayspace{8pt}}
\appto\small{\setdisplayspace{5.5pt}}
\normalsize

\section{Introduction}\label{intro}

Euler's gamma function has no zeros and has a simple pole at each point of
\[
                 \Lambda=\{0,-1,-2,\ldots\},
\]
with no other poles. How much of its differential behaviour follows from
these facts alone? To see the freedom allowed by the pole data, let $G$
be any zero-free meromorphic function on $\C$ with precisely these poles
and multiplicities. At a point of $\Lambda$, the quotient $G/\Gamma$
has a removable singularity and its limiting value is the ratio of two
nonzero residues. Thus $G/\Gamma$ extends to a zero-free entire function.
Since $\C$ is simply connected, this quotient has an entire logarithm.
Consequently the functions in question~are~exactly
\begin{equation}\label{family}
                   G(z)=\Gamma(z)\exp h(z),\qquad h\ \text{entire}.
\end{equation}

To state Bank's question, write $T(r,f)$ for the Nevanlinna characteristic
of a meromorphic function $f$ on $\C$, and put
\[
 K=\mathcal M_0=\{a\text{ meromorphic on }\C:T(r,a)=o(r)
                         \text{ as }r\to\infty\}.
\]
A meromorphic function $f$ is \emph{differentially algebraic} over $K$
if it satisfies an identity
\[
 P(f,f',\ldots,f^{(n)})=0,\qquad
 0\ne P\in K[U_0,U_1,\ldots,U_n],
\]
for some $n\ge 0$. Otherwise it is \emph{differentially transcendental}
over $K$, or \emph{hypertranscendental} over $K$. Equivalently, each
finite list $f,f',\ldots,f^{(n)}$ is algebraically independent~over~$K$.

H\"older \cite{Holder} established the differential transcendence of
$\Gamma$ over $\C(z)$. Bank and Kaufman
\cite[Theorem~5 and Proposition~8]{BK} extended this conclusion to $K$. Bank \cite{Bank} then asked whether it holds for every member of
the family~\eqref{family}.

\medskip
\noindent\textbf{Bank's conjecture.}
\emph{For every entire function $h$, the function $\Gamma\exp h$ is
differentially transcendental over $K$.}
\medskip

The scale $o(r)$ is natural here. If $N(r,G)$ denotes the integrated
counting function of the poles of $G$, then Stirling's formula gives
\begin{equation}\label{count}
 N(r,G)=\log r+\sum_{1\leq k\leq r}\log\frac{r}{k}
       =r+O(\log r).
\end{equation}
Thus the poles alone contribute a term of linear growth to $T(r,G)$.
A nonzero member of $K$ cannot vanish at all these points. In contrast,
the pole data give no upper bound on the growth of the entire factor
in \eqref{family}.

The functional equation of $\Gamma$ also changes under this perturbation.
In fact,
\[
 \frac{G(z+1)}{G(z)}=z\exp\bigl(h(z+1)-h(z)\bigr).
\]

\Needspace{6\baselineskip}
\noindent The multiplier on the right is rational precisely when $h(z+1)-h(z)$
is constant. Indeed, division by $z$ would give a zero-free entire
rational function, necessarily constant. Differentiation gives
$h'(z+1)=h'(z)$, so $h(z+1)-h(z)$ is constant. In connection with Markus's conjecture, L\"u
\cite{Lu2025} studied differential algebraic independence for solutions
of $y(z+1)=\alpha(z)y(z)$ under suitable hypotheses on a rational
multiplier $\alpha$. For $h(z)=z^2$, for example, the multiplier
$z\exp(2z+1)$ is transcendental.

One approach to Bank's conjecture is to restrict $h$ while allowing
equations of arbitrary order and degree. Bank \cite{Bank} proved the
conjecture when $h$ or $h'$ has only finitely many zeros. In 1980 Bank \cite{Bank80} proved that it suffices to have, for some
$j\ge0$ and $a\in\C$,
\[
 N\left(r,\frac{1}{h^{(j)}-a}\right)=o\bigl(T(r,h^{(j)})\bigr)
\]
outside a set of finite linear measure, where $h^{(0)}=h$.
Writing $\psi=\Gamma'/\Gamma$, Huang and Ng \cite[Theorem~1]{HN}
proved the conjecture under the conditions
\[
 T(r,\psi)=o\bigl(T(r,h^{(j)})\bigr),\qquad
 \delta(a,h^{(j)})>0
\]
for some $j\ge0$ and $a\in K$, with the growth condition understood
outside such an exceptional set. Here $\delta$ denotes the Nevanlinna
deficiency.

A second approach leaves $h$ arbitrary and asks which differential
equations can be excluded. The \emph{order} of a differential monomial is
the largest order of a derivative that occurs in it. Its \emph{total degree}
counts all factors, including repetitions. For example, $(G'')^5$ has
order two and degree five. Huang and Ng \cite[Theorem~2]{HN} excluded
all \emph{distinguished} equations over $K$, of arbitrary order, for every
entire $h$. In a distinguished polynomial the monomials have pairwise
distinct total degrees. Such polynomials also occur in work of
L\"u \cite{Lu2018,Lu2019} on the gamma function and Dirichlet series.

Our first result allows all monomials up to order two.
\begin{theorem}\label{order2}
For every entire function $h$, the functions $G,G',G''$, where
$G=\Gamma\exp h$, are algebraically independent over $K$.
\end{theorem}
Thus no nonzero $P\in K[U_0,U_1,U_2]$ satisfies $P(G,G',G'')=0$,
regardless of its total degree. Theorem~\ref{order2} and
\cite[Theorem~2]{HN} impose different restrictions. The latter allows
derivatives of arbitrary order, whereas Theorem~\ref{order2} allows
arbitrarily many terms of the same degree within the second-order problem.

The distinction already matters for quadratic expressions. At a pole $p$
with residue $c_p$, the leading terms of $GG''$ and $2(G')^2$ are both
$2c_p^2(z-p)^{-4}$. They cancel at \emph{every} pole, whatever the
choice of $h$. A comparison of the highest pole orders therefore cannot
by itself rule out an equation involving their difference.

To remove the dependence on the residues, we pass to the logarithmic
derivative. Put $D=d/dz$ and
\begin{equation}\label{logder}
                u=\frac{G'}{G}=\psi+h'.
\end{equation}
If $G(z)=g_p(z)/(z-p)$ near $p\in\Lambda$, with $g_p$ holomorphic
and $g_p(p)\ne0$, then
\[
        u(z)=-\frac{1}{z-p}+\frac{g_p'(z)}{g_p(z)}.
\]
In particular, $N(r,u)=N(r,G)$ and all residues of $u$ are $-1$.
The identities
\begin{equation}\label{bell2}
          \frac{G''}{G}=u'+u^2,\qquad
          \frac{GG''-2(G')^2}{G^2}=u'-u^2
\end{equation}
show how a homogeneous polynomial of degree $d$ in $G,G',G''$ becomes a
polynomial in $u,u'$ after division by $G^d$. This operation
preserves nontriviality. Indeed, a homogeneous polynomial $P_d$ is
determined by $P_d(1,X,Y)$, and the substitution $Y\mapsto Y+X^2$
has inverse $Y\mapsto Y-X^2$. The transformed equation can be implicit
in $u'$. For instance,
\[
 \frac{G(G'')^2-2(G')^2G''+G^3}{G^3}=(u')^2-u^4+1.
\]
There is no a priori bound on the degree in $u'$.

For $A=\sum_{j=0}^q a_jD^j$ with $a_j\in K$, write $A\in K[D]$.
If $a_q\ne0$ we write $\ord A=q$.
We take $D^0=1$ to be the identity operator. In $D(A(u))$ the
coefficients are differentiated as well. We prove the following result.

\begin{theorem}\label{main}
Let $h$ be entire, and define $G$ and $u$ by \eqref{family} and
\eqref{logder}. For each nonzero $A\in K[D]$, put $v=A(u)$.
Then $v$ and $Dv$ are algebraically independent over $K$.
In fact, $G,v,Dv$ are algebraically independent over $K$.
\end{theorem}

Taking $A=1$ gives Theorem~\ref{order2} by \eqref{bell2}.
Taking $A=D^j$ shows that every pair of consecutive derivatives of
$u$, together with $G$, is algebraically independent over $K$.

Although $N(r,u)=O(r)$, the proximity $m(r,u)$ can be arbitrarily
large. A relation between $v$ and $v'$ would allow us to control a
\emph{linear combination} of derivatives of $v$ instead. When $v$ is
transcendental over $K$, the finite dimension of $K(v,v')$ over $K(v)$
yields an operator $0\ne B\in K[D]$. A Clunie estimate bounds $m(r,B(v))$
up to a logarithmic error. A second use of algebraic dependence removes
this error and gives $m(r,B(v))=o(r)$ without a growth restriction on $h$.

Section~\ref{prelims} explains why this estimate contradicts the theorem
of Bank and Kaufman under the assumed relation. Section~\ref{sec:construction}
constructs $B$ for general meromorphic functions with $N(r,f)=O(r)$.
We prove the main theorems in Section~\ref{proofs} and study higher
derivatives in Section~\ref{symbols}.

\medskip
\noindent\textbf{Use of generative AI.}
The authors used ChatGPT (OpenAI) to explore proof strategies, including
the construction of the operator in Lemma~\ref{smallcomb}, to help develop
and check arguments, to locate references and to draft and revise the text.
Both authors checked the mathematical arguments and references, made the
necessary revisions and take full responsibility for the paper.

\Needspace{8\baselineskip}
\section{Preliminaries and the role of the gamma function}\label{prelims}

\subsection{Nevanlinna estimates and the coefficient field}

We use standard notation from Nevanlinna theory \cite{Hayman,Laine}.
In $T(r,f)=m(r,f)+N(r,f)$, $m(r,f)$ is the circular mean of
$\log^+|f|$, and $N(r,f)$ counts poles with multiplicity.
We write $\overline N(r,f)$ for the corresponding integrated counting
function in which each distinct pole is counted once. The functions
$N(r,1/f)$ and $\overline N(r,1/f)$ count zeros of $f$ in the same two ways.

For a nonconstant meromorphic function $f$ and a fixed $j\ge1$, the
lemma on the logarithmic derivative gives
\begin{equation}\label{ld}
 m\left(r,\frac{D^jf}{f}\right)=
     O\bigl(\log^+T(r,f)+\log r\bigr)
\end{equation}
outside a set of finite linear measure. For $f$ of finite order the
right-hand side can be replaced by $O(\log r)$ for all large $r$.
We will use the following elementary way of removing exceptional radii.
If $T(r,f)=O(r)$ off a set $E$ of finite linear measure, then each
sufficiently large interval $[r,r+1]$ contains a point $t\notin E$.
Monotonicity gives $T(r,f)\le T(t,f)=O(t)=O(r)$. The same argument
works for $o(r)$. We use this observation for $T$, without assuming
any monotonicity of $m$.

The estimates
\[
 \max\{T(r,f+g),T(r,fg)\}\le T(r,f)+T(r,g)+O(1),\qquad
 T(r,1/f)=T(r,f)+O(1)
\]
(the second for $f\not\equiv0$) show that $K$ is a field.
Every nonconstant $a\in K$ has finite order. At a pole of $a$ of
order $m$, the derivative $a'$ has order $m+1\le2m$. Hence
\[
 T(r,a')\le 2N(r,a)+m(r,a)+m(r,a'/a)=o(r)
\]
by \eqref{ld}. Thus $K$ is closed under differentiation.

\subsection{Differential algebra over a field of meromorphic functions}

We give the field arguments used below. Let $E$ be any field of meromorphic
functions closed under $D$, and write $E\langle f\rangle$ for the field
of rational expressions over $E$ in $f,f',f'',\ldots$. Then $f$ is
differentially algebraic over $E$ if and only if $E\langle f\rangle$
has finite transcendence degree over $E$ (see also \cite{BK,Laine}).

Indeed, take a relation of least order $n$. By minimality the lower
derivatives are algebraically independent over $E$, so $D^nf$ is
algebraic over $E_0=E(f,\ldots,D^{n-1}f)$, with $E_0=E$ if $n=0$.
Write $p(X)=\sum b_i X^i$ for its minimal polynomial over $E_0$.
Differentiating $p(D^nf)=0$ gives
\[
 p_X(D^nf)D^{n+1}f=-\sum_i (Db_i)(D^nf)^i .
\]
Here $Db_i\in E_0(D^nf)$ by the quotient rule, and
$p_X(D^nf)\ne0$ since an irreducible polynomial in characteristic
zero is separable. Thus $E_0(D^nf)$ is closed under $D$ and contains
every higher derivative. Conversely, finite transcendence degree forces a
polynomial relation among sufficiently many successive derivatives.

Two consequences will be useful. First, sums, products and quotients
with nonzero denominator of differentially algebraic functions are again
differentially algebraic. Indeed, adjoining finitely many such functions
and their derivatives still gives finite transcendence degree.
Second, if $f$ is differentially algebraic over $E$ and $y$ is
differentially algebraic over $E\langle f\rangle$, then $y$ is
differentially algebraic over $E$, by the tower formula for
transcendence degrees. For $y'=fy$ one can see this directly since
every derivative of $y$ belongs to $E\langle f\rangle(y)$.

One illustration of this principle is the deduction by Liao and Yang
\cite[Theorem~3.3]{LY} of the differential transcendence of the Riemann
zeta function over $K$ from the gamma-function theorem of Bank and
Kaufman. To check that $z\mapsto1-z$ preserves $K$, take $a\in K$
and set $b(z)=a(z+1)$. Then $a(1-z)=b(-z)$. Rotation
invariance and the translation estimate in \cite[Lemma~1]{AHH}
with $\varepsilon=1$ yield
\[
 T(r,a(1-z))=T(r,b)\le 2T(r+1,a)+O(1)=o(r).
\]
Thus a differential equation over $K$ for $\zeta(z)$ would give one for
$\zeta(1-z)$ by the chain rule. The functional equation
\[
 \zeta(1-z)=2(2\pi)^{-z}\cos(\pi z/2)\,\Gamma(z)\zeta(z)
\]
would then imply differential algebraicity of $\Gamma$, since the
exponential and cosine factors satisfy linear differential equations.
Liao and Yang \cite[Theorem~3.4]{LY} also proved algebraic independence
of $\Gamma$ and $\zeta$ over $\C(z)$. Taking $f(s)=s$ in the
corollary of L\"u \cite[p.~1033]{Lu2019} gives algebraic independence
of $\Gamma^{(n)}$ and $\zeta$ over $K$ for each fixed $n\ge0$.

\subsection{An obstruction to small proximity}

The entire term $h'$ in \eqref{logder} need not be differentially algebraic.
A bound on the proximity of just one linear combination of derivatives
of $u$ will force $h'$ to be differentially algebraic over $K$.

\begin{lemma}\label{analytic}
If $u$ is differentially algebraic over $K$, then no nonzero $L\in K[D]$ can satisfy
$m(r,L(u))=o(r)$ outside a set of finite linear measure.
\end{lemma}
\begin{proof}
Let $L=\sum_{j=0}^{q}\ell_jD^j$ with $\ell_q\ne0$ and assume such an estimate holds.
We compare $L(u)$ with $L(\psi)$, using only proximity functions at first.
Since $\Gamma$ has finite order, \eqref{ld} gives $m(r,\psi)=O(\log r)$. Its poles are
simple and form $\Lambda$, and \eqref{count} gives $N(r,\psi)=r+O(\log r)$, so
$T(r,\psi)=O(r)$. Applying \eqref{ld} to $\psi$ itself gives, for $j\ge1$,
\[
 m(r,D^j\psi)\le m(r,D^j\psi/\psi)+m(r,\psi)=O(\log r).
\]
Since each $\ell_j\in K$, it follows that
\[
 m(r,L(\psi))\le \sum_{\ell_j\ne0}
       \bigl(m(r,\ell_j)+m(r,D^j\psi)\bigr)+O(1)=o(r).
\]
By linearity and \eqref{logder}, on the nonexceptional radii we obtain
\[
 m(r,L(h'))\le m(r,L(u))+m(r,L(\psi))+O(1)=o(r).
\]
The distinction between proximity and characteristic matters here.
The function $L(\psi)$ may still have many poles, but the principal
parts of $u$ and $\psi$ cancel before we apply $L$.
Since~$h'$~is~entire,~$N(r,L(h'))\le\sum_{\ell_j\ne0}N(r,\ell_j)=o(r)$. Hence
$T(r,L(h'))=o(r)$, first outside the exceptional set and then for all large radii.
Putting $b=L(h')$, we have $b\in K$. In particular,
\[
             \sum_{j=0}^q\ell_j D^j(h')-b=0
\]
is a nontrivial differential equation for $h'$ over $K$.
By hypothesis $u$ is also differentially algebraic over $K$, so the
same is true of $\psi=u-h'$. Since $\Gamma'=\psi\Gamma$, the tower
argument above implies that $\Gamma$ is differentially algebraic over
$K$. This contradicts the theorem of Bank and Kaufman
\cite[Theorem~5 and Proposition~8]{BK}.
\end{proof}

\subsection{Separating the homogeneous components}

Write $P=\sum_d P_d$, where $P_d$ is the sum of all monomials of total
degree $d$. In general an identity $P(f,f',\ldots)=0$ need not hold
separately in each degree. For example, $f=\sin z$ satisfies
$(f')^2+f^2-1=0$. For the family \eqref{family}, the following
separation is a consequence of Bank's growth estimate
\cite{BankGrowth}, as stated in \cite[Lemma~A]{HN}. We give the
argument for this family to make clear where the absence of zeros enters.

\begin{lemma}\label{homog}
Let $P$ be a differential polynomial over $K$.
If $P(G,G',\ldots,G^{(n)})\equiv0$, then
$P_d(G,G',\ldots,G^{(n)})\equiv0$ for every $d$.
\end{lemma}
\begin{proof}
Put $V_j=G^{(j)}/G$ for $1\le j\le n$ and set
$H_d=P_d(1,V_1,\ldots,V_n)$. By homogeneity,
\begin{equation}\label{scaled}
                    \sum_d H_d G^d=0.
\end{equation}
All poles of $V_j$ lie in $\Lambda$, since $G$ has no zeros.
Their orders are $j$, since division by $G$ removes one order of the
pole of $G^{(j)}$. Consequently \eqref{count} and \eqref{ld} give
\[
 T(r,V_j)=jN(r,G)+O\bigl(\log^+T(r,G)+\log r\bigr)
\]
outside a set of finite linear measure. Each $H_d$ is a fixed polynomial
in the $V_j$ with coefficients in $K$, so on the same radii
\[
               T(r,H_d)\le C\bigl(r+\log^+T(r,G)\bigr).
\]

Suppose some $H_d$ is not identically zero, and let $s$ be the largest
such index. Equation~\eqref{scaled} forces $s\ge1$. On the arcs where
$|G|>1$, divide \eqref{scaled} by $H_s G^{s-1}$ to obtain
$|G|\le\sum_{d<s}|H_d/H_s|$ almost everywhere. The zeros of $H_s$
cause no difficulty, since \mbox{$T(r,1/H_s)=T(r,H_s)+O(1)$}.~Hence
\[
 m(r,G)\le \sum_{d<s}m(r,H_d/H_s)+O(1)
         \le C_1\bigl(r+\log^+T(r,G)\bigr).
\]
Adding $N(r,G)=O(r)$ and absorbing the logarithm into the left-hand
side gives \mbox{$T(r,G)=O(r)$} outside the exceptional set, and thus for
all large $r$. By \eqref{ld}, $m(r,u)=O(\log r)$. But the original
nontrivial relation makes $G$, and hence $u$, differentially algebraic
over $K$. This contradicts Lemma~\ref{analytic} with $L=1$.
Therefore every $H_d$ vanishes identically, as required.
\end{proof}

In particular, a nonzero distinguished polynomial over $K$ cannot vanish on
$G,G',\ldots,G^{(n)}$, since each of its nonzero homogeneous components
is a single monomial and every derivative of $G$ has poles.
For a related estimate on the part of lowest degree, see
Huang and Ng \cite[Lemma~2 and Remark~3]{HN} and Li \cite[Lemma~4.1]{Li}.

\section{A linear combination with small proximity}\label{sec:construction}

\subsection{An elementary example and a Clunie estimate}
Consider a nonconstant meromorphic solution of
\[
                        (f')^2=f^2+a,\qquad a\in K.
\]
For $a=-1$ the function $f(z)=\cosh z$ is an entire solution.
The estimate \mbox{$|f(z)|\le\exp|z|$} gives $m(r,f)\le r$. On the other hand,
the Poisson estimate for the subharmonic function $\log|f|$ gives
$\log\cosh(r/2)\le3m(r,f)$. Thus $m(r,f)$ need not be $o(r)$.
A different quantity can be controlled. Differentiating gives $2f'(f''-f)=a'$.
Multiplying by $f'$ and using the original equation to eliminate $(f')^2$ yields
\[
                f^2(f''-f)=\tfrac12 a'f'-a(f''-f).
\]
The right-hand side has degree at most one in $f$ and its derivatives.
The factor $f^2$ on the left therefore allows us to apply a Clunie
estimate to $f''-f$. We will obtain an identity of this kind from an
arbitrary algebraic relation between $f$ and $f'$.

We record Clunie's estimate \cite{Clunie} with the contribution of the coefficients in
$K$ made explicit. For rational coefficients see Liao and Ye \cite[Lemma~2.1]{LiaoYe}.

\begin{lemma}[Clunie estimate]\label{clunie}
Let $f$ be a nonconstant meromorphic function and let $P[f]$ and $Q[f]$ be differential
polynomials in $f$ over $K$. Suppose that for an integer $n\ge1$,
\begin{equation}\label{clunierel}
                  f^nP[f]=Q[f],\qquad \deg Q\le n,
\end{equation}
where the degree counts all factors of $f$ and its derivatives. Then
\begin{equation}\label{cluniebound}
 m(r,P[f])\le C\bigl(\log^+T(r,f)+\log r\bigr)+o(r)
\end{equation}
outside a set of finite linear measure. If $f$ has finite order, then $m(r,P[f])=o(r)$
without exceptional radii.
\end{lemma}
\begin{proof}
A term of either polynomial can be written as
\[
 a\prod_{j=0}^s(D^jf)^{i_j}
     =a f^{|I|}\prod_{j=1}^s\left(\frac{D^jf}{f}\right)^{i_j},
 \qquad |I|=i_0+\cdots+i_s.
\]
On the arcs of $|z|=r$ where $|f|\le1$, use this expression for the terms of $P[f]$ and
bound $|f|^{|I|}$ by one. On the other arcs use \eqref{clunierel} in the form
$P[f]=Q[f]/f^n$. Each term now contains the factor $|f|^{|I|-n}\le1$ because $\deg Q\le
n$. Taking $\log^+$ and circular means gives
\[
 m(r,P[f])\le\sum_a m(r,a)+C_1\sum_{j=1}^s m\left(r,\frac{D^jf}{f}\right)+O(1),
\]
where $a$ runs over the coefficients of both polynomials and $s$ is the largest
derivative order. The first sum is $o(r)$, so \eqref{ld} proves both assertions.
\end{proof}

\Needspace{10\baselineskip}
\subsection{Construction of the operator}

There are two issues. We must find a linear combination that occurs
in a suitable identity, and we must control the logarithmic term in
\eqref{cluniebound} without assuming that $f$ has finite order.

\begin{lemma}\label{smallcomb}
Let $f$ be meromorphic on $\C$ with $N(r,f)=O(r)$. If $f$ and $f'$ are algebraically
dependent over $K$, there is a nonzero linear differential operator $B\in K[D]$ such
that
\[
                            m(r,B(f))=o(r).
\]
The operator $B$ must be nonzero, but $B(f)$ may vanish identically.
If $f$ is transcendental over $K$ and $f'$ has algebraic degree $d$
over $K(f)$, one can take $\ord B\le d$.
\end{lemma}

\begin{proof}
\emph{Step 1. A root bound.}
If a meromorphic function $g$ satisfies a monic equation
\[
                   g^p+\sum_{i=0}^{p-1}a_i g^i=0,
\]
then $|g|\le 1+\sum_i|a_i|$ almost everywhere on each circle. Indeed, where $|g|>1$ we
can divide by $|g|^{p-1}$ after taking absolute values. Hence
\begin{equation}\label{rootbound}
                   m(r,g)\le\sum_i m(r,a_i)+O(1).
\end{equation}
If $f$ is algebraic over $K$, use \eqref{rootbound} with $g=f$ and $a_i\in K$. We may then take $B=1$.

\emph{Step 2. A linear relation over $K(f)$.}
Assume now that $f$ is transcendental over $K$. A nonzero polynomial relation between
$f$ and $f'$ gives a nonzero polynomial in $f'$ with coefficients in $K(f)$. Let
$p(Y)=\sum_{i=0}^d c_iY^i$ be the minimal polynomial of $f'$ over $K(f)$. Put
$F=K(f,f')$. A basis of $F$ over $K(f)$ is
\[
                    \{(f')^i:0\le i<d\}.
\]
The displayed elements are independent by minimality of $p$.
Higher powers reduce by $p(f')=0$, and the Euclidean algorithm
gives an inverse modulo $p$ for any denominator that does not
vanish at $f'$. Thus these elements also span $F$.

The field $K(f)$ need not be closed under differentiation. However,
each $c_i$ is a rational function of $f$ with coefficients in $K$, so
the quotient rule gives $Dc_i\in F$. Differentiating $p(f')=0$ gives
\[
            f''=-\frac{\sum_i(Dc_i)(f')^i}{p_Y(f')}\in F,
\]
where $p_Y$ denotes the derivative with respect to $Y$. In characteristic zero, $p_Y$ is
a nonzero polynomial of smaller degree than $p$. Thus $p_Y(f')$ cannot
vanish identically, by minimality. Its isolated zeros do not prevent
division in the field of meromorphic functions. Since $f''\in F$, the
quotient rule gives $DF\subset F$. In particular, every derivative of
$f$ lies in $F$.

The $d+1$ elements $f,f',\ldots,f^{(d)}$ of this $d$-dimensional vector space are
linearly dependent over $K(f)$. Clearing denominators yields
\begin{equation}\label{linrel}
                  \sum_{j=0}^d p_j(f)D^jf=0,
              \qquad p_j(X)\in K[X],
\end{equation}
with at least one $p_j$ nonzero. Here we use the transcendence of $f$
over $K$ to identify $K(X)$ with $K(f)$ by evaluation at $X=f$.

\emph{Step 3. Extracting an operator over $K$.}
The coefficients in \eqref{linrel} still depend on $f$. To remove
this dependence we collect the coefficients of the highest power of
the indeterminate $X$ in the polynomials $p_j(X)$.

Let $n=\max_{p_j\ne0}\deg p_j$ and write
\[
        p_j(X)=\sum_{k=0}^n b_{kj}X^k,\qquad
        B_k=\sum_{j=0}^d b_{kj}D^j.
\]
Set $B=B_n$ and $w=B(f)$. By the choice of $n$, some $b_{nj}$ is nonzero, so $B\ne0$ and
$\ord B\le d$. If $n=0$, \eqref{linrel} gives $w=0$ and we are done. Otherwise
\eqref{linrel} becomes
\begin{equation}\label{extraction}
                   f^n w=-\sum_{k=0}^{n-1} f^kB_k(f).
\end{equation}
Each term on the right has total degree at most $k+1\le n$, since $B_k(f)$ is linear in
$f$ and its derivatives. Lemma~\ref{clunie} thus gives
\begin{equation}\label{wbound}
             m(r,w)\le C\bigl(\log^+T(r,f)+\log r\bigr)+o(r)
\end{equation}
outside a set of finite linear measure.

\emph{Step 4. Removing the logarithmic error.}
So far we have not used the bound on the poles of $f$.
It will enter in comparing $T(r,f)$ and $T(r,w)$ in both directions. If $w$ is algebraic
over $K$, \eqref{rootbound} already gives $m(r,w)=o(r)$. Suppose instead that $w$ is
transcendental over $K$. Since $w\in F$, it is algebraic over $K(f)$. Clearing
denominators gives a nonzero $R(X,Y)\in K[X,Y]$ with $R(f,w)=0$. Viewed as a polynomial
in $X$, $R(X,w)$ is nonzero because $w$ is transcendental over $K$. It has positive
degree since $R(f,w)=0$. Thus $f$ is algebraic over $K(w)$.

More explicitly, write $R(X,Y)=\sum_{i=0}^{p}R_i(Y)X^i$ with
$R_p\ne0$. Then $p\ge1$, $R_p(w)\not\equiv0$~and
\[
        f^p+\sum_{i=0}^{p-1}\frac{R_i(w)}{R_p(w)}f^i=0 .
\]
Every coefficient of this monic polynomial is a rational expression in $w$ over $K$. Its
characteristic is at most $C_1 T(r,w)+o(r)$ by the elementary estimates for sums,
products and reciprocals. Applying \eqref{rootbound} to $f$ and using $N(r,f)=O(r)$, we
get
\begin{equation}\label{compare}
                  T(r,f)\le C_2 T(r,w)+O(r).
\end{equation}
On the other hand, differentiation raises the order of an existing pole by one and
creates no new poles. At a pole of order $\nu$ of $f$, each $D^jf$ with $j\le d$
has pole order at most $\nu+d\le(d+1)\nu$. In estimating the pole
order of the sum defining $w$, we take the maximum of these orders,
adding the possible contributions from the coefficients. This gives
\[
 N(r,w)\le(d+1)N(r,f)+\sum_{b_{nj}\ne0}N(r,b_{nj})=O(r).
\]
Combining this with \eqref{wbound} and \eqref{compare} gives
\[
              T(r,f)\le C_3r+C_4\log^+T(r,f)
\]
outside a set of finite linear measure. Since $C_4\log^+x\le x/2$ for all sufficiently
large $x$, we obtain $T(r,f)=O(r)$ there and hence for all large $r$ by monotonicity.
Finally, the finite-order conclusion of Lemma~\ref{clunie} applied to \eqref{extraction}
gives $m(r,w)=o(r)$ without exceptional radii.
\end{proof}

\subsection{What happens for functions of infinite order?}

The proof shows that when $f$ has infinite order the constructed
$w=B(f)$ must be algebraic over $K$. Indeed, the other case led to
$T(r,f)=O(r)$. This conclusion does not force $f$ itself to have
finite order. For example, let
\[
    g(z)=\cosh\sqrt z=\sum_{k=0}^{\infty}\frac{z^k}{(2k)!},
    \qquad f=\exp g.
\]
The series defines an entire function and
$|g(z)|\le\exp(\sqrt{|z|})$. Hence $T(r,g)\le\sqrt r$ and
$g,g'\in K$. We have $(D-g')f=0$, yet the Poisson estimate
for $\log |f|$ on the disc of radius $2r$ yields
\[
 \cosh\sqrt r=\log|f(r)|\le 3m(2r,f)=3T(2r,f).
\]
This lower bound implies that $f$ has infinite order.

\section{Proofs of the main theorems}\label{proofs}

\subsection{A relation between a linear combination and its derivative}

\begin{proof}[Proof of the first assertion of Theorem~\ref{main}]
Suppose that $v=A(u)$ and $Dv$ are algebraically dependent over $K$.
In particular $v$ is differentially algebraic over $K$. Write
$A=\sum_{j=0}^q a_jD^j$ with $a_q\ne0$. Then
\[
                 a_qD^qu+\cdots+a_0u=v
\]
is a nontrivial differential equation for $u$ over $K\langle v\rangle$.
For $q=0$ it simply says $u=v/a_0$. In either case the field argument
in Section~\ref{prelims} shows that $u$ is differentially algebraic over
$K$.

We next check the pole hypothesis in Lemma~\ref{smallcomb}. At
$p\in\Lambda$ the pole of $D^ju$ has order $j+1$. At any other point
a pole of $v$ must come from a coefficient. Allowing for poles of the
coefficients also at points of $\Lambda$ gives
\[
 N(r,v)\le(q+1)N(r,u)+\sum_{a_j\ne0}N(r,a_j)=O(r).
\]
By Lemma~\ref{smallcomb} there exists a nonzero
$B=\sum_{i=0}^t b_iD^i\in K[D]$, with $b_t\ne0$, such that
$m(r,B(v))=o(r)$.

Set $L=B\circ A$. The product rule gives
\[
       D^i(a_jD^ju)=\sum_{\ell=0}^i\binom{i}{\ell}
                     (D^\ell a_j)D^{i+j-\ell}u.
\]
All coefficients belong to $K$, and the only contribution to
$D^{t+q}u$ in $L(u)$ comes from $i=t$, $j=q$, $\ell=0$.
Its coefficient is $b_ta_q\ne0$. Thus $L\ne0$ and
$m(r,L(u))=m(r,B(v))=o(r)$, in contradiction to Lemma~\ref{analytic}.
\end{proof}

\Needspace{9\baselineskip}
\subsection{Adjoining the original function}

\begin{proof}[Proof of the second assertion of Theorem~\ref{main}]
Put $v=A(u)$ and suppose
\[
 \sum_k G^k Q_k(v,Dv)=0,\qquad Q_k(X,Y)=\sum_{a,b}c_{kab}X^aY^b,
\]
with $c_{kab}\in K$ and some $Q_k\ne0$. Set $m=1+\ord A$. Then
\[
 v=\frac{P[G]}{G^m},\qquad Dv=\frac{R[G]}{G^{m+1}},
\]
where $P,R$ are homogeneous differential polynomials over $K$ of degrees $m,m+1$.
Indeed, starting with $u=G'/G$, we apply the quotient rule
\[
 D\left(\frac{H[G]}{G^j}\right)
 =\frac{G\,D(H[G])-jG'H[G]}{G^{j+1}}.
\]
If $H$ is homogeneous of degree $j$, the new numerator is homogeneous of degree $j+1$,
even when $D$ acts on its coefficients. Bringing terms to a common denominator preserves
equality of numerator degree and denominator exponent.

For example, the numerators for $u$ and $Du$ are $G'$ and
$GG''-(G')^2$, of degrees one and two. In general, if
$D^ju=H_j[G]/G^{j+1}$, then
\[
 P[G]=\sum_{j=0}^{m-1}a_jG^{m-j-1}H_j[G].
\]
Every summand has degree $(m-j-1)+(j+1)=m$.

For $N=\max_{c_{kab}\ne0}\{ma+(m+1)b\}$, multiplication by $G^N$ gives
\[
 0=\sum_{k,a,b} c_{kab}\,G^{N+k-ma-(m+1)b}P[G]^aR[G]^b.
\]
The exponent of $G$ is nonnegative. The total degree of the summand indexed by $(k,a,b)$ is
\[
 N+k-ma-(m+1)b+ma+(m+1)b=N+k.
\]
Distinct values of $k$ therefore give distinct homogeneous components. Lemma~\ref{homog}
gives $G^{N+k}Q_k(v,Dv)=0$ separately for each $k$. If any group of
terms cancels as a formal differential polynomial, the same identity
holds for that group automatically. Choose $k$ with $Q_k\ne0$. Dividing
by $G^{N+k}$ gives $Q_k(v,Dv)=0$, contrary to the first assertion of
Theorem~\ref{main}.
\end{proof}

\begin{proof}[Proof of Theorem~\ref{order2}]
Take $A=1$ in Theorem~\ref{main}. The three functions $G,u,u'$
are algebraically independent over $K$. We have
\[
  u=G'/G,\quad u'=G''/G-u^2,\qquad
  G'=Gu,\quad G''=G(u'+u^2).
\]
These formulas give both inclusions in
$K(G,G',G'')=K(G,u,u')$. The common field has transcendence degree
three over $K$. Since $G,G',G''$ generate it, they are algebraically
independent~over~$K$.
\end{proof}

\Needspace{10\baselineskip}
\section{Relations involving higher derivatives}\label{symbols}

\subsection{Two necessary conditions at the largest weight}
Let $U_j$ represent $G^{(j)}$, with $U_0=G$. For a monomial $U^I=\prod_{j=0}^n
U_j^{i_j}$, its total degree and its weight are
\[
                 |I|=\sum_j i_j,\qquad \wt(I)=\sum_j j i_j.
\]
At a simple pole of $G$, $G^{(j)}$ has pole order $j+1$. The product of the derivative
factors of $U^I$ therefore has pole order $|I|+\wt(I)$. Once the degree is fixed, terms
of largest weight have the largest possible pole order at a point where the coefficients
are regular.

Fix a nonzero homogeneous component $P_d=\sum_{|I|=d}a_IU^I$ and put
$s=\max\{\wt(I):|I|=d,\ a_I\ne0\}$. Define
\[
 S_0=\sum_{\substack{|I|=d\\ \wt(I)=s}}a_I,\qquad
 S_1=\sum_{\substack{|I|=d\\ \wt(I)=s}}a_I\prod_{j=0}^n(j!)^{i_j}.
\]
For example, the two terms of $U_0U_4-4U_1U_3$ have degree two and weight four. They
give $S_1=24-4\cdot6=0$, but $S_0=1-4=-3$. The next proposition shows why cancellation
of the leading Laurent coefficient alone is insufficient.

\begin{proposition}\label{tests}
Let $0\ne P\in K[U_0,\ldots,U_n]$. If $P(G,DG,\ldots,D^nG)=0$, then $S_0=S_1=0$
identically for each nonzero homogeneous component of $P$.
\end{proposition}
\begin{proof}
By Lemma~\ref{homog}, each homogeneous component vanishes separately. Fix a nonzero
component $P_d$ of degree $d$ and largest weight $s$.

At a simple pole $p$ of $G$ with residue $c_p$, the leading Laurent coefficient of
$D^jG$ is $(-1)^j j!c_p$. If all coefficients are regular at $p$, the coefficient of
$(z-p)^{-d-s}$ in $P_d(G,DG,\ldots,D^nG)$ is $(-1)^s c_p^d S_1(p)$. Thus every pole of
$G$ is either a zero of $S_1$ or a pole of some $a_I$. If $S_1\not\equiv0$, the
simplicity of the poles of $G$ gives
\[
 \begin{aligned}
 N(r,G)=\overline N(r,G)&\le \overline N(r,1/S_1)+\sum_{a_I\ne0}\overline N(r,a_I)\\
       &\le T(r,S_1)+\sum_{a_I\ne0} T(r,a_I)+O(1)=o(r),
 \end{aligned}
\]
contrary to \eqref{count}. Hence $S_1=0$.

To prove $S_0=0$, put $B_j=D^jG/G$. Then $B_0=1$ and
\[
               B_{j+1}=DB_j+uB_j.
\]
For $j\ge1$ this gives $B_j=u^j+R_j[u]$, where $R_j$ is a differential polynomial of
total degree at most $j-1$ with constant coefficients. Indeed, differentiation does not
raise the total degree in $u$ and its derivatives, and multiplication by $u$ raises it
by one. If $s=0$, the component is a single term $aU_0^d$ and cannot vanish. Thus
$s\ge1$. Division by $G^d$ now gives
\[
 0=\sum_{|I|=d}a_I\prod_{j=1}^n B_j^{i_j}
     =S_0u^s+R[u],\qquad \deg R\le s-1.
\]
If $S_0\ne0$, we have $u^{s-1}u=-R[u]/S_0$. When $s=1$, this implies $u\in K$, contrary
to \eqref{count}. When $s\ge2$, Lemma~\ref{clunie} with $n=s-1$ and $P[u]=u$ gives
\[
             m(r,u)\le C\bigl(\log^+T(r,u)+\log r\bigr)+o(r)
\]
outside a set of finite linear measure. Since $N(r,u)=O(r)$, we obtain $T(r,u)=O(r)$ as
at the end of the proof of Lemma~\ref{smallcomb}. Applying the finite-order conclusion
of Lemma~\ref{clunie} gives $m(r,u)=o(r)$. The original relation makes $G$ and hence $u$
differentially algebraic over $K$. Lemma~\ref{analytic} with $L=1$ gives a
contradiction. Thus $S_0=0$.
\end{proof}

\subsection{A degree bound for three derivatives}
\begin{corollary}\label{gaps}
Let $0\le i<j<k$, $g=\gcd(j-i,k-j)$ and $b=(k-i)/g$. No nonzero polynomial over $K$ in
$G^{(i)},G^{(j)},G^{(k)}$ of total degree $d<2b$ can vanish. In particular this excludes
all relations of total degree at most three in any such triple. It also follows from
Proposition~\ref{tests} that no nonzero polynomial over $K$ of total degree at most two
in $G,G',G'',G'''$~can~vanish.
\end{corollary}
\begin{proof}
Suppose a relation of degree less than $2b$ exists. By Lemma~\ref{homog}, we may work
with a nonzero homogeneous component of degree $d<2b$.

Let $(l,m,n)$ and $(l',m',n')$ be two exponent triples of the same degree and weight.
Writing $\Delta l=l'-l$ and similarly for $\Delta m,\Delta n$, we have
\[
 \Delta l+\Delta m+\Delta n=0,\qquad (j-i)\Delta l=(k-j)\Delta n.
\]
Thus their difference is an integer multiple of $(a,-b,c)$, where $a=(k-j)/g$,
$c=(j-i)/g$ and $a+c=b$. Three distinct triples of the same weight would have middle
exponents spanning at least $2b$, whereas all lie between $0$ and $d$. Hence at most two
monomials can occur at a~given~weight.

If only one term has the largest weight, $S_0=0$ is impossible. If two terms have that
weight, write their coefficients as $a_1,a_2$ and order the triples so that
\[
                  (l',m',n')=(l+at,m-bt,n+ct),\qquad t\ge1.
\]
Proposition~\ref{tests} gives
\[
 a_1+a_2=0,\qquad
 a_1(i!)^l(j!)^m(k!)^n+a_2(i!)^{l'}(j!)^{m'}(k!)^{n'}=0.
\]
Dividing the second equation by $(i!)^l(j!)^m(k!)^n$ gives
\[
            a_1+a_2\left(\frac{(i!)^a(k!)^c}{(j!)^b}\right)^t=0.
\]
The successive differences of $\log(n!)$ are $\log(n+1)$ and strictly increase. Since
$i<j<k$, $a+c=b$ and $ai+ck=bj$, strict convexity gives
\[
                a\log(i!)+c\log(k!)>b\log(j!).
\]
The factorial ratio is therefore greater than one. The two equations force $a_1=a_2=0$,
a contradiction. As $b=a+c\ge2$, the degree bound includes every cubic relation.

For $U_iU_j$ with $0\le i\le j\le3$, the only repeated weights are $2,3,4$. The pairs of
values of $i!j!$ are $(2,1),(6,2),(6,4)$, respectively. Thus $S_0=S_1=0$ excludes every
quadratic component as well. Linear and constant components have no repeated weights.
\end{proof}

For $G,G',G^{(k)}$ the bound is $d<2k$ when $k\ge2$. For $k=2$,
Theorem~\ref{order2} covers~all~degrees.

The strict inequality in Corollary~\ref{gaps} reflects a limitation of
the two conditions in Proposition~\ref{tests}. With $a,b,c$ as in the
proof, put
\[
 X=U_i^aU_k^c,\qquad Y=U_j^b,\qquad
 \rho=\frac{(i!)^a(k!)^c}{(j!)^b}.
\]
\looseness=-1\relax
Since $X$ and $Y$ both have degree $b$ and weight $bj$, the nonzero
polynomial $(X-Y)\allowbreak{(X-\rho Y)}$ has degree $2b$ and all its terms have
weight $2bj$. Setting each $U_\ell=1$ makes the first factor zero,
and setting each $U_\ell=\ell!$ makes the second factor zero. These
evaluations give $S_0$ and $S_1$, respectively. Thus both conditions
hold at degree $2b$. Nevertheless, neither factor can vanish on the
derivatives of $G$, by Corollary~\ref{gaps} applied at degree $b$.

\subsection{A cancellation at order three}

The two conditions in Proposition~\ref{tests} may hold
simultaneously. Consider the polynomial
\[
           U_0^2U_3-5U_0U_1U_2+4U_1^3.
\]
All three monomials have degree three and weight three. Here
$S_0=1-5+4=0$ and $S_1=6-10+4=0$. This example involves four
derivatives, counting $G$ itself, so the assertion for triples in
Corollary~\ref{gaps} does not apply. Nevertheless, the identity
\[
 \frac{G^2G'''-5GG'G''+4(G')^3}{G^3}
        =u''-2uu'=(u'-u^2)'
\]
shows that vanishing would give $u'-u^2\in\C$. This contradicts
Theorem~\ref{main} with $A=1$. Thus in some cases the second-order
theorem still applies after both leading coefficients have cancelled.

\subsection{Nonconsecutive derivatives of the logarithmic derivative}
For nonconsecutive derivatives of $u$ over $\C$ we use the Briot--Bouquet
classification. For a cubic family see Shi, Liao and Zhang \cite{SLZ}.

\begin{proposition}
For $0\le i<j$, the functions $u^{(i)}$ and $u^{(j)}$ are algebraically independent over
$\C$, with no restriction on $j-i$ or on total degree.
\end{proposition}
\begin{proof}
Eremenko, Liao and Ng \cite[Theorem~1]{ELN} proved that if $f$ is meromorphic on $\C$,
has a pole and satisfies $P(f^{(n)},f)\equiv0$ for $n\ge1$ and $0\ne P\in\C[X,Y]$, then
$f$ is elliptic, rational or of the form $R(e^{az})$ with $R\in\C(X)$ and $a\ne0$. One
can always pass to an irreducible factor of $P$ that vanishes identically on the pair.

Suppose a nonzero $Q\in\C[X,Y]$ satisfies $Q(u^{(i)},u^{(j)})=0$. Set $f=u^{(i)}$,
$n=j-i\ge1$ and $P(X,Y)=Q(Y,X)$. Then $P(f^{(n)},f)=0$ has constant coefficients, and
$f$ is meromorphic on $\C$. At each $p\in\Lambda$, differentiating the local expansion
of $u$ gives
\[
              f(z)=\frac{(-1)^{i+1}i!}{(z-p)^{i+1}}+O(1).
\]
Since $f$ is holomorphic elsewhere, its pole set is exactly $\Lambda$.

Thus $f$ has infinitely many poles and cannot be rational. The other two cases give a
period $\omega\ne0$ (take $2\pi i/a$ for $R(e^{az})$). The pole at $0$ would force both
$\omega$ and $-\omega$ to lie in~$\Lambda$,~a~contradiction.
\end{proof}

\Needspace{11\baselineskip}
\subsection{The remaining third-order problem}
The next open case in this approach is the algebraic independence of
$G,G',G'',G'''$ over $K$. Since $G'''/G=u''+3uu'+u^3$, a homogeneous relation reduces to one in $u,u',u''$. Even if $u''$ is algebraic over $K(u,u')$, the analogue of \eqref{linrel} has coefficients polynomial in both $u$ and $u'$. A term $u^k(u')^\ell D^ju$ has degree $k+\ell+1$, so collecting the largest power of $u$ need no longer give the degree bound in \eqref{extraction}.

In particular, the coefficient of the largest power of $u$ could
contain $u'$. A Clunie estimate for the resulting product would not
directly give the small proximity of a linear differential operator
applied to $u$ that Lemma~\ref{analytic} requires.

\backmatter

\section*{Statements and Declarations}

\noindent\textbf{Funding.}
This work was supported by the Guangdong Basic and Applied Basic Research
Foundation (Grant No.~2021A1515010062). 

\medskip
\noindent\textbf{Competing interests.}
The authors have no relevant financial or non-financial interests~to~disclose.

\medskip
\noindent\textbf{Data availability.}
No datasets were generated or analysed in this study.

\renewcommand{\bibfont}{\normalfont\small}
\setlength{\bibsep}{.5\baselineskip}

\end{document}